%% file: 2026.10.12.coxpofGorenstein.tex
\documentclass[10pt, a4paper]{article}

\usepackage[top=2.5cm, bottom=2.5cm, left=2.5cm, right=2.5cm]{geometry}

\usepackage[T1]{fontenc}

\usepackage{amsmath}
\usepackage{amssymb}[2002/01/22]
\usepackage{amsthm}
\usepackage{booktabs}
\usepackage{MnSymbol}
\usepackage{verbatim}

\usepackage[all,color,cmtip]{xy}

\usepackage[inline]{enumitem}
\usepackage{tikz}

\usepackage[hidelinks]{hyperref}

\input{makra.tex}

\numberwithin{equation}{section}
\numberwithin{table}{section}

\newtheorem{theorem}[equation]{Theorem}
\newtheorem{corollary}[equation]{Corollary}
\newtheorem{lemma}[equation]{Lemma}

\newtheorem{proposition}[equation]{Proposition}

\newtheorem{problem}[equation]{Problem}{\bf}{\it}
\newtheorem{problems}[equation]{Problems}{\bf}{\it}

\newtheorem*{theoremA}{Theorem A}{\bf}{\it}
\newtheorem*{theoremB}{Theorem B}{\bf}{\it}
\theoremstyle{definition}
\newtheorem{remark}[equation]{Remark}{\bf}{\rm}
{\bf}{\rm}
\newtheorem{definition}[equation]{Definition}{\bf}{\rm}
\newtheorem{example}[equation]{Example}{\bf}{\rm}

\title{On the Coxeter polynomial of a Gorenstein algebra}
\author{Andrzej Mr\'oz\footnote{Faculty of Mathematics and Computer Science, Nicolaus Copernicus University in Toru\'n, ul. Chopina 12/18, Toru\'n, 87-100, Poland; E-mail: A. Mr\'oz: amroz@mat.umk.pl} }
\date{}

\begin{document}

\maketitle

\begin{abstract}
The Coxeter transformation associated with a finite-dimensional algebra is an important homological invariant, which encodes the behaviour of the Auslander–Reiten translation at the level of the Grothendieck group. Its characteristic polynomial, called the Coxeter polynomial, is a simple derived equivalence invariant, which has  been studied by many authors, so far mainly for algebras of finite global dimension. In this work, we study these invariants in a more general context: for Gorenstein algebras (or, even more generally, for Hom-finite triangulated categories with a Serre functor). We propose a framework for a systematic study of the Coxeter polynomial by describing the general properties of its factorization into the so-called \lq\lq singular'' and \lq\lq numerical'' parts. We show that the singular Coxeter polynomial of an arbitrary gentle algebra has the form $(t-1)^c$, and in this way we obtain a simple criterion for deciding when the Coxeter polynomial of a gentle algebra is palindromic (self-reciprocal). Moreover, we show that the Coxeter polynomial of any selfinjective algebra is a product of cyclotomic polynomials and is either palindromic or antipalindromic, and we give a concrete description of its factorization for certain classes of selfinjective algebras. We also present applications of these numerical properties of the Coxeter polynomial to various aspects of the study of triangulated categories.
\end{abstract}

\smallskip


\section{Introduction}
The Coxeter polynomial $\coxp_A(t)$ of a finite-dimensional algebra $A$ by design controls the eigenvalues of the Coxeter transformation, that is, it encodes some aspects of the action of the Auslandr-Reiten translation and the Serre functor at the level of the Grothendieck group (see Definition \ref{def:coxp} and Remark \ref{rem:coxp}). However, several results show that the coefficients of $\coxp_A(t)$, its factors and the spectrum store more information on homological and representation theoretic properties of $A$, like Hochschild cohomologies \cite{Happel.Trace},
representation type  \cite{RCox,DlabRingelEigenvalues} (cf.~Example \ref{ex:cyccats}(a)),  shape of components of  the Auslander-Reiten quiver \cite{LPwild, Zhang, MP, MP2} (cf.~Example \ref{ex:cyccats}(f)), asymptotic behaviour of  Auslander-Reiten translation \cite{PT, LPwild,Xi,Zhang}. There are also known results relating the study of the Coxeter transformation and the Coxeter polynomial with spectral graph theory \cite{ACampo,Sim.AM2022},  Lie theory \cite{Bourbaki} and number theory
 \cite{HironakaCyclot,LPwild,LPCheby,LPFuchsian, PMahler,LPtrends,MZaj2}.

Most of the results mentioned above were proved for algebras
of finite global dimension. Our aim is to study the Coxeter transformation and the Coxeter polynomial in a more general context: for Gorenstein algebras, that is, finite-dimensional algebras $A$ such that $A$ as a left and as a right $A$-module has finite injective dimension, see \cite{HappelGorenstein}. The study of the Coxeter polynomial in this generality  seems to be a largely unexplored area, cf.~\cite{LadkaniICRA}. Recall that the following important classes are Gorenstein:
\begin{itemize}[topsep=2bp,parsep=0px]
\item all algebras
of finite global dimension,
\item selfinjective algebras \cite{SkowYama},
\item gentle algebras \cite{GeiRei05},
\item cluster-tilted algebras \cite{KellerReiten},
\end{itemize}
 and many more.
Gorenstein algebras are a large class of algebras for which the Coxeter polynomial is defined and it naturally generalizes the \lq\lq classical'' case of finite global dimension, see Definition \ref{def:coxp}, Remark \ref{rem:coxp} and Remark \ref{rem:NakioldD1}(a). However, a part of our paper is devoted to study the Coxeter polynomial in even more general setting: for Hom-finite triangulated categories with a Serre functor (see Sections \ref{sec:coxp} and \ref{sec:numerical}), or, in abstract terms, for bilinear lattices in the sense of Lenzing \cite{Lkth} (see Section \ref{sec:decomp}).

We focus, among other things, on number-theoretic properties of the Coxeter polynomial $\coxp(t)$ like questions whether $\coxp(t)$ is cyclotomic (that is, if all complex roots  of $\coxp(t)$ have modulus 1, see Theorem \ref{thm:Kronecker}), self-reciprocal or palindromic (that is, $\coxp(t) = t^n\coxp(t^{-1})$), or antipalindromic (that is, $\coxp(t)=-t^n\coxp(t^{-1})$).
These properties reveal interesting bridges to other branches of mathematics. For instance, the study of cyclotomic factors provides direct links to number-theoretic aspects of spectral graph theory and issues related with Salem numbers, Pisot numbers and Lehmer problem, see \cite{HironakaCyclot,ACampo,LakatosSalem,McKS,PMahler}.
On the other hand, recall that other known characteristic polynomials  are often (anti)palindromic (under certain assumptions), for example: the Alexander polynomial of a knot \cite{Alexander_poly}, Coxeter polynomial(s) of a Coxeter group \cite{Dotti} or the Poincar\'e polynomial of an element in a Coxeter group \cite{Richmond_pal2,Carrel_pal}.
For example, it was shown in \cite{Carrel_pal} that for  a crystallographic Coxeter group $W$,  the Poincar\'e polynomial of $w\in W$ is palindromic if and only if the associated Schubert variety $X_w$ is rationally smooth (see also other interesting problems related to palindromicity in \cite{Richmond_pal2, Richmond_pal}). This may be viewed as a (far) analogue of the finite global dimension case for algebras (cf.~Remark \ref{rem:coxp}(d),(e)). We provide some quite surprising applications of numerical properties of the Coxeter polynomial for: the problem of existence of a tilting sheaf over a smooth complete variety (see Lemma \ref{lem:tiltingsheaf}), and the problem of the coincidence of spectra of the Coxeter transformation and its inverse (see Proposition \ref{prop:specofPhi} and Remark \ref{rem:Han}), a property observed earlier for some particular cases by Dlab-Ringel \cite{DlabRingelEigenvalues} and Han \cite{HanEntropy}. This can again be regarded as a kind of analogue of the fact that in some Coxeter groups all Coxeter elements are conjugate. We note that, besides revealing interesting analogies, numerical properties of the Coxeter polynomial like these studied in this paper were successfully applied to prove various representation theoretic facts, see
\cite{LPtrends,MP, MP2,PMahler,LPwild,LPCheby,LPFuchsian}.

As a starting point for a systematic study of the Coxeter polynomial of a Gorenstein algebra we propose the following fact. By $k$ we denote a fixed field.

\begin{theoremA}\label{prop:main} Let $A$ be a finite-dimensional Gorenstein $k$-algebra. Then the Coxeter polynomial $\coxp_A(t)$ of $A$ decomposes in $\ZZ[t]$ as follows:
$$
\coxp_A(t) = \rcoxp_A(t) \cdot \ncoxp_A(t),
$$
with monic polynomials $\rcoxp_A(t), \ncoxp_A(t)\in \ZZ[t]$ having the following properties:
\begin{enumerate}[label={\textnormal{(\alph*)}},topsep=4bp,parsep=1px]
\item ${\rm deg}\,\rcoxp_A(t)=c$ and $\rcoxp_A(0)=\pm 1$,
\item ${\rm deg}\,\ncoxp_A(t)=n-c$, $\ncoxp_A(0)= 1$ and $\ncoxp_A(t)$ is palindromic,
\end{enumerate}
where $c=\crk C_A:=n-\rk C_A$ is the corank of the Cartan matrix $C_A\in\MM_n(\ZZ)$ of $A$, which coincides with the rank of the Grothendieck group $K_0(\CD_{sg}(A))$ of the singularity category $\CD_{sg}(A)=\Db(A)/{\rm per}\,A$   of $A$.
\end{theoremA}

The polynomials $\rcoxp_A(t), \ncoxp_A(t)$ in Theorem A are uniquely determined derived invariants for $A$  and we call them the \dff{singular Coxeter polynomial} and the \dff{numerical Coxeter polynomial}, respectively (see Definition \ref{def:rncoxp} and Corollary \ref{cor:trianginvrn}). The proof of Theorem A follows from a  more general Proposition \ref{prop:coxpdecomp} and it is given at the end of Section \ref{sec:decomp}. We also provide some general sufficient conditions for the (anti)palindromicity of the Coxeter polynomial in Corollary \ref{cor:apal}.

As a non-trivial  illustration of Theorem A we provide the following description of the canonical decomposition of the Coxeter polynomial for all gentle algebras, in particular, it provides a simple criterion for its palindromicity. Recall that gentle algebras are a prominent class of Gorenstein algebras containing algebras of arbitrary global dimension (including infinite) and they play an important role in contemporary representation theory for their multiple connections and applications in various parts of algebra and geometry, see \cite{HKK,LPFukaya,Labardini,APS23} and Section \ref{sec:gentle}.
\begin{theoremB}\label{thm:gentle}  Let $A$ be a gentle algebra with the Cartan matrix $C_A\in\MM_n(\ZZ)$. Then the singular Coxeter polynomial of $A$ has the form  $\rcoxp_A(t) = (t-1)^c$, thus the Coxeter polynomial of $A$ decomposes as
$$
\coxp_A(t) = (t-1)^c \cdot \ncoxp_A(t),
$$
where $c=\crk C_A$. In particular, the Coxeter polynomial $\coxp_A(t)$ is either palindromic or antipalindromic and it is palindromic if and only if the corank $c$ is even.
\end{theoremB}
The proof of Theorem B is given at the end of Section \ref{sec:gentle}. It follows, among other things, from a detailed study of the behaviour of Auslander-Reiten translation on \lq\lq radical'' perfect complexes with the use of tools from \cite{JM2}, see Proposition \ref{prop:gentleX}. We note that we do not use a general description of the Coxeter polynomial for gentle algebras given recently in \cite[Theorem C]{JM2}.

In the final part we study selfinjective algebras (see Section \ref{sec:selfinj}), another large class of Gorenstein algebras. We show that the Coxeter polynomial of any selfinjective algebra is cyclotomic, and it is palindromic or antipalindromic, see Proposition \ref{prop:selfinj}. We discuss in a more detail two classes of selfinjective algebras: weakly symmetric algebras (see Lemma \ref{lem:sym}) and a class of Nakayama algebras (see Lemma \ref{lem:Nak}). Among others, we provide formulas describing their singular and numerical Coxeter polynomials. In particular, we show examples of Gorenstein algebras with $\rcoxp_A(t)$ different than $(t-1)^c$ (cf.~Theorem B).

\section{Coxeter polynomial of a triangulated category}\label{sec:coxp}

Let $k$ denote a fixed field and let $\CD$ be a skeletally small triangulated $k$-category with suspension functor $\shifts:\CD\to\CD$, see \cite{HDb2,HartResidues}. The category $\CD$  is called \dff{Hom-finite} if it satisfies the following two conditions. For all objects $X,Y$ in $\CD$:
\begin{itemize}[topsep=3bp,parsep=0px]
\item[(F1)]
$\dim_k\Hom_{\CD}(X,Y)< \infty$,
\item[(F2)]
$\Hom_{\CD}(X,\shifts^i(Y))=0$ for almost all $i\in\ZZ$.
\end{itemize}
By $K_0(\CD)$ we denote the Grothendieck group of $\CD$ defined by means of distinguished triangles, see \cite[III.1]{HDb2}. We will usually assume that the Grothendieck group $K_0(\CD)$ is a \dff{lattice}, that is, it is finitely generated  free abelian group. 

The canonical example of a Hom-finite triangulated category for this paper is the perfect (derived) category  over a finite-dimensional $k$-algebra. We briefly recall  the necessary notions, for the details we refer to \cite{ASS, HDb2}. Given  a finite-dimensional $k$-algebra $A$, let $\mod A$ (resp.~$\proj A$, $\injs A$)
denote the category of all finite-dimensional right $A$-modules (resp.~the full subcategories of $\mod A$ induced by all finite-dimensional projective and  injective $A$-modules, respectively).
 Denote by $\Db(A):=\Db(\mod A)$ (resp.~$\per A$) the bounded derived category of $\mod A$ (resp.~the perfect category, which by definition is the full triangulated subcategory of $\Db(A)$ consisting of perfect complexes, that is, complexes quasi-isomorphic to bounded complexes with terms in $\proj A$). Following \cite{Buch, OrlovSing} we consider the Verdier quotient $\CD_{sg}(A)=\Db(A)/{\rm per}\,A$ called the singularity category of $A$.
 Recall that two algebras $A$ and $A'$ are derived equivalent (i.e., $\Db(A)$ and $\Db(A')$ are triangle equivalent) if and only if the categories $\per A$ and $\per A'$ are triangle equivalent, see~\cite{Rickard}. Moreover, $\per A$ is triangle equivalent with the homotopy category $\Kb(\proj A)$ of bounded complexes with terms in  $\proj A$. Thus clearly, $\CD:=\per A$ is  Hom-finite. Note that $\Db(A)$ in general does not satisfy (F2). However, in case the global dimension $\gldim(A)$ of $A$ is finite then $\per A=\Db(A)$, thus  $\CD_{sg}(A)$ is trivial.

Inspired by \cite{HDb2, ASS} (see also \cite{LadkaniICRA}),  we consider the following notions.

\begin{definition} Given a Hom-finite triangulated category $\CD$,  the $\ZZ$-bilinear form $\langle -,- \rangle=\langle -,- \rangle_\CD: K_0(\CD)^2\to\ZZ$ defined on the Grothendieck group $K_0(\CD)$ of $\CD$
by the formula
\[
\langle [X],[Y] \rangle=\sum_{i \in \ZZ} (-1)^i \dim_k\Hom_{\CD}(X,\shifts^i(Y)),
\]
for the classes $[X],[Y]\in K_0(\CD)$ of objects $X,Y$ in $\CD$, is called the \dff{Euler bilinear form} or the \dff{Euler characteristic} of $\CD$.
  The corresponding quadratic form  $q=q_\CD:K_0(\CD)\to\ZZ$ given by
$q(x) := \langle x,x \rangle$ is called the \dff{Euler quadratic form} of $\CD$.
\end{definition}
Clearly, by (F1)-(F2), the Euler bilinear (resp.~quadratic) form is a well-defined integral bilinear (resp.~quad\-ra\-tic) form. They have the following properties (see \cite{HDb2, JM2} and \cite{LadkaniICRA}).

\begin{remark}\label{rem:eulf}
\begin{enumerate}[label={\textnormal{(\alph*)}},topsep=3bp,parsep=0px]
\item Any $k$-linear triangulated functor $\CF:\CD\to\CD'$ between Hom-finite triangulated categories $\CD,\CD'$ induces a map $F=[\CF]:K_0(\CD)\to K_0(\CD')$.
If $\CF$ is an equivalence, the map $[\CF]$ is a group isomorphism which is also an isometry of
the corresponding Euler forms, that is, $\langle Fx,Fy \rangle_{\CD'}=\langle x,y \rangle_\CD$ and $q_{\CD'}(Fx)=q_\CD(x)$ for all $x,y\in K_0(\CD)$.
\item  Given a finite-dimensional $k$-algebra $A$, the canonical embeddings  $\mod A\hookrightarrow\Db(A)$ and $\proj A\hookrightarrow\Kb(\proj A)$ induce isomorphisms of Grothendieck groups $K_0(\mod{A}){\cong}K_0(\Db(A))$  and $K_0(\proj A){\cong}$ $K_0(\per A)$.
    The groups  $K_0(\proj A)$ and $K_0(\mod A)$ are lattices with bases  $\{[P_i]\}_{i=1}^n$ (resp.~$\{[S_i]\}_{i=1}^n$), where
   $\{P_i\}_{i=1}^n$ (resp.~$\{S_i\}_{i=1}^n$) are the complete sets of representatives of isomorphism classes of indecomposable projective (resp.~simple) $A$-modules with ${\rm top}\,P_i=S_i$, $i=1,\ldots,n$. Moreover, the Gram matrix of $\langle -,- \rangle_A:=\langle -,- \rangle_{\per A}$ in the basis $\{[P_i]\}_{i=1}^n$ is the \dff{Cartan matrix} of $A$: \begin{equation}\label{eq:Cartan}C_A=[\dim_k\Hom_{A}(P_i,P_j)]_{i,j}\in\MM_n(\ZZ).\end{equation}
   Recall that $C_A=\F_A\cdot \comp_A$, where $\F_A={\rm diag}(\dim_k{\rm End}_{A}(S_i))_{i=1}^n\in\MM_n(\ZZ)$ and $\comp_A=[[P_j:S_i]]_{i,j}\in\MM_n(\ZZ)$ is the \dff{composition matrix} of $A$, that is, $[P_j:S_i]$ denotes the multiplicity of $S_i$ in a composition series of $P_j$. Note that $\comp_A$ is the matrix of the so-called \dff{Cartan homomorphism} $K_0(\per A)\to K_0(\Db(A))$, i.e., the mapping induced by the embedding $\per A\hookrightarrow\Db(A)$ (the matrix taken in the bases $\{[P_i]\}_{i=1}^n$ and $\{[S_i]\}_{i=1}^n$, respectively). 

\item Take $\CD=\per A$ for $A$ as in (b), and assume that $\gldim(A)<\infty$. Then $\per A=\Db(A)$ and ${\rm det}(\comp_A)=\pm1$ thus ${\rm det}(C_A)\neq 0$. Moreover, by applying the Cartan homomorphism (which is an isomorphism in this case) 
    we verify that
     the Euler forms coincide with the \lq\lq classical'' Euler forms of the  category $\mod A$ as those considered in \cite{ASS, HDb2, Ri}. Moreover, if $k$ is algebraically closed and $A$ is a basic triangular $k$-algebra of $\gldim(A)\leq 2$ then $q_A:=q_{\per A}$ coincides with the Tits form of $A$, see \cite{BongartzTits}.

\end{enumerate}
\end{remark}

Fix a Hom-finite triangulated category $\CD$. Recall that a \dff{Serre functor} in $\CD$ is  an additive triangle auto-equivalence $\nu:\CD\to\CD$ with isomorphisms
\begin{equation}\label{eq:Serre}\Hom_{\CD}(X,\nu(Y))\cong D\Hom_{\CD}(Y,X),
\end{equation}
natural in $X$ and $Y$, where $D$ denotes the standard $k$-duality, see \cite{BondalOrlov,RvdB}. Recall that a Serre functor is unique for $\CD$ up to a  natural
isomorphism.

   Given a matrix $M\in\MM_n(R)$ for $R=\ZZ$ or $R=\QQ$, by the characteristic polynomial of $M$ we mean the monic polynomial $\chp{M}(t):=\det(tI-M)\in R[t]$. Similarly, for an endomorphism $F:K\to K$ of a finitely generated free  $R$-module $K$ we set $\chp{F}(t):=\det(tI-F)\in R[t]$, where $F$ is identified with its matrix in a fixed basis of $K$. Following \cite{LadkaniICRA} and \cite{LPtrends} we define the following central notions for our paper.
\begin{definition}\label{def:coxp} Let $\CD$ be a Hom-finite triangulated category whose Grothendieck group $K_0(\CD)$ is a lattice. Assume that $\CD$ has a Serre functor $\nu:\CD\to\CD$. Then
\begin{enumerate}[label={\textnormal{(\alph*)}},topsep=3bp,parsep=0px]

\item The induced automorphism $\Phi=\Phi_\CD:=-[\nu]:K_0(\CD)\to K_0(\CD)$ is called the \dff{Coxeter transformation} of $\CD$.
\item The characteristic polynomial $\coxp(t)=\coxp_\CD(t):=\chp{\Phi}(t)\in\ZZ[t]$  of $\Phi$ is called the \dff{Coxeter polynomial} of $\CD$.
\end{enumerate}
\end{definition}

Given a finite-dimensional $k$-algebra $A$ such that $\per A$ has a Serre functor, its Coxeter transformation (resp.~polynomial) is the Coxeter transformation (resp.~polynomial) $\Phi_A:=\Phi_\CD$ (resp.~$\coxp_A(t):=\coxp_\CD(t)$) of $\CD=\per A$.

\begin{remark}\label{rem:coxp} Let $\CD$ be a Hom-finite triangulated category as in Definition \ref{def:coxp}. Denote by $C=C_\CD\in\MM_n(\ZZ)$  the Gram matrix of the Euler characteristic $\langle -,- \rangle_\CD$ in a fixed basis of $K_0(\CD)$.
\begin{enumerate}[label={\textnormal{(\alph*)}},topsep=3bp,parsep=0px]
\item By  the results of \cite[\S I]{RvdB} and their extension to an arbitrary field by \cite[Theorem 3.10]{IyamaYoshino}, if $\CD$ is Krull-Schmidt then the existence of a Serre functor $\nu:\CD\to\CD$ implies the existence of Auslander-Reiten triangles in $\CD$ (cf.~\cite{HDb2}).  Moreover, in this case $\tau:=\shifts^{-1}\nu$ is the Auslander-Reiten translation in $\CD$, thus its induced map on $K_0(\CD)$ is $[\tau]=-[\nu]$, cf.~\cite{Ri,LPtrends}.

\item If $\nu:\CD\to\CD$ is a Serre functor then $\langle [X],[\nu]([Y]) \rangle=\langle [Y],[X] \rangle$ by \eqref{eq:Serre}, thus  $CS=C^\tr$ where $S$ is the matrix of $[\nu]$ (in the same basis as the Gram matrix $C$).
\item  If the Euler characteristic $\eulfs_\CD$ is non-degenerate (that is, $\eulf{x}{-}_\CD=0$ implies $x=0$), equivalently, if  ${\rm det}(C)\neq 0$, then $S=C^{-1}C^\tr$ and $\Phi_\CD=-C^{-1}C^\tr$ by (b).  Observe that in this situation the matrix $C^{-1}C^\tr$ has integer coefficients (this can sometimes help to recognize if a Serre functor exists).
\item If $\CD=\per A$ for a finite-dimensional algebra $A$ with $\gldim(A)<\infty$ then the Cartan matrix $C_A$ satisfies ${\rm det}(C_A)\neq 0$ and we may take as $C=C_A$ (cf.~Remark \ref{rem:eulf}(b)). In this case the matrix of $\Phi_A=\Phi_\CD$ coincides with the \lq\lq classical'' Coxeter matrix  studied in \cite{ASS,Ri} (up to base change). 

\item In case ${\rm det}(C)\neq 0$, the matrix formula $\Phi=-C^{-1}C^\tr$ implies that $\coxp(t)$ is a  \dff{palindromic} (self-reciprocal) polynomial, that is, $\coxp(t) = t^n\coxp(t^{-1})$, i.e., $\coxp(t)=a_nt^n+a_{n-1}t^{n-1}+\ldots+a_1t+a_0$, where $a_i=a_{n-i}\in\QQ$ for $0\leq i \leq n$, see \cite{Pnato} (some alternative argument is given in Proposition \ref{prop:specofPhi}(c) below). Observe that since the Coxeter polynomial is monic we always have  $a_n=a_0=1$.
\end{enumerate}
\end{remark}

The invariance with respect to triangle equivalences of the Coxeter polynomial in some particular contexts is well-known (see \cite{LPtrends,LadkaniICRA}). For completeness, we present a sketch of proof in our general setting.

\begin{lemma}\label{lem:trianginv} Let $\CD,\CD'$ be Hom-finite triangulated categories.   Assume that $\CD$ has a Serre functor and the Grothendieck group $K_0(\CD)$ is a lattice.
 If $\CD$ and $\CD'$ are triangle equivalent  then $\CD'$ has a Serre functor, $K_0(\CD')$ is a lattice and  $\coxp_\CD(t)=\coxp_{\CD'}(t)$.
\end{lemma} 
\begin{proof} Fix a triangle equivalence $\CF:\CD\to\CD'$ and let $F=[\CF]:K_0(\CD)\to K_0(\CD')$ denote the homomorphism induced on  Grothendieck groups. Since $\CF$ is an equivalence, $F$ is an isomorphism thus $K_0(\CD')$ is a lattice.
If $\nu_\CD:\CD\to\CD$ is a Serre functor  of $\CD$ then we verify directly that $\nu_{\CD'}:=\CF\circ\nu_\CD\circ\CF^{-1}$ is a Serre functor for $\CD'$, where $\CF^{-1}:\CD'\to\CD$ is a quasi-inverse of $\CF$ (cf.~\cite[\S 1]{BondalOrlov}). Thus $[\nu_{\CD'}]=[\CF]\circ[\nu_\CD]\circ[\CF]^{-1}$. This means that $\Phi_{\CD'}=F\Phi_{\CD}F^{-1}$ so $\varphi_\CD(t)=\varphi_{\CD'}(t)$.
\end{proof}

The following general open problem is one of the main inspirations for our work.

\begin{problem}[{{Lenzing-de la Pe\~na \cite{LPtrends}}}] \label{prob:LP} Describe necessary and/or sufficient conditions for a polynomial to be the Coxeter polynomial $($of a category or an algebra from a certain class$)$.
\end{problem}

For instance, in the case $\det(C_\CD)\neq 0$, the palindromicity is an example of such a necessary condition, see Remark \ref{rem:coxp}(e).
Note that while computing the Coxeter polynomial $\varphi(t)$ for a concrete category or an algebra is a simple task, but providing a compact formula for $\varphi(t)$ for a non-trivial class can be difficult and such a formula is known only for a few classes of algebras, mainly of finite global dimension, see \cite{LPtrends, LPCheby,LPFuchsian,MP2, Pcyclotalgebras,Honepoint, JM2,LadkaniICRA}.

 Recall that  a finite-dimensional $k$-algebra $A$ is  \dff{Gorenstein} if $A$ as a left and as a right $A$-module has finite injective dimension, see \cite{HappelGorenstein}.
As we mentioned in the introduction, the class of Gorenstein algebras include
 all algebras of finite global dimension, but also selfinjective algebras \cite{SkowYama}, gentle algebras \cite{GeiRei05}, and cluster-tilted algebras \cite{KellerReiten}.

 \begin{remark}\label{rem:NakioldD1}
 (a) If $A$ is a Gorenstein algebra then  the Nakayama functor $\nu=D{\rm Hom}_A(-,A):\proj A\to \injs A$ induces a Serre functor $\nu:\mathcal{K}^b(\proj A)\to \mathcal{K}^b(\injs A)=\mathcal{K}^b(\proj A)$, cf.~\cite{LadkaniICRA}.
 In other words, $\CD=\per A$ has a Serre functor thus the Coxeter polynomial $\coxp_A(t)=\coxp_\CD(t)$ is defined for $A$ (cf.~Remark \ref{rem:eulf}(b)).

 \smallskip

 (b) Given a Hom-finite triangulated category whose Grothendieck group $K_0(\CD)$ is a
lattice and the Gram matrix $C=C_\CD\in\MM_n(\ZZ)$  has $\det(C)\neq 0$ (cf.~Remark \ref{rem:coxp}(c)), we may define the Coxeter polynomial of $\CD$ even if $\CD$ does not admit a Serre functor. Namely, we set $\coxp(t)=\coxp_\CD(t):=\chp{\Phi}(t)\in\QQ[t]$ for $\Phi=\Phi_\CD:=-C^{-1}C^\tr\in\MM_n(\QQ)$.
 Note that such $\coxp(t)$  is well-defined. Indeed,  if $C'$ is the Gram matrix of $\eulfs_\CD$ in a different basis then $C=F^\tr C'F$ for some $\ZZ$-invertible $F\in\MM_n(\ZZ)$. Thus $\det C'=\det C$ and
\begin{equation}\label{eq:simPhi}
-C^{-1}C^\tr=-F^{-1}C'^{-1}(F^{\tr})^{-1} F^\tr C'^\tr F=F^{-1}(-C'^{-1}C'^\tr)F.
\end{equation}
By arguments of Remark \ref{rem:coxp}(e), such $\coxp(t)$ is always palindromic.
Moreover, $\coxp_\CD(t)$ is a triangle equivalence invariant, since any triangle equivalence $\CF:\CD\to\CD'$ induces the isometry $F=[\CF]:K_0(\CD)\to K_0(\CD')$, that is, $\langle Fx,Fy \rangle_{\CD'}=\langle x,y \rangle_\CD$ (see Remark \ref{rem:eulf}(a)). Thus we have $C=F^\tr C'F$, for $C=C_\CD$, $C'=C_{\CD'}$ and here $F$ is identified with its matrix in the corresponding bases of $K_0(\CD)$ and $K_0(\CD')$. This means that we may repeat the calculation \eqref{eq:simPhi} to show that  $\varphi_\CD(t)=\varphi_{\CD'}(t)$.
Note that in general $\coxp_\CD(t)$ can have  non-integer (rational) coefficients, but if $\CD$ has a Serre functor then $\coxp_\CD(t)$ has integer coefficients since in this case $\coxp_\CD(t)$ coincides with the Coxeter polynomial of Definition \ref{def:coxp} by Remark \ref{rem:coxp}(c).
 \end{remark}

\section{Numerical properties of the Coxeter polynomial}\label{sec:numerical}

For a polynomial $f(t)\in\QQ[t]$, we denote by $\spec(f):=\{\lambda\in\CC: f(\lambda)=0\}$ its complex spectrum and by $\rho(f):={\rm max}\{|\lambda|:\lambda\in \spec(f)\}$ its spectral radius. Given $n\geq 1$, by $\cyc_n\in\ZZ[t]$ we denote the \dff{$n$-th} (irreducible) \dff{cyclotomic polynomial}, that is, $\cyc_n$ is the unique irreducible polynomial in $\ZZ[t]$ such that $\spec(\cyc_n)$ consists of all $n$-th primitive roots of unity. Equivalently, $\cyc_n$ is the unique irreducible polynomial in $\ZZ[t]$ which divides $t^n-1$ and does not divide $t^m-1$ for any $m<n$. For instance, $\cyc_1=t-1$, $\cyc_2=t+1$, $\cyc_3=t^2+t+1$, $\cyc_4=t^2+1$ etc. The role played by the cyclotomic polynomials is highlighted by the celebrated Kronecker's theorem which can be formulated as follows. 

\begin{theorem}[{{\cite{KronCyclot}}}]\label{thm:Kronecker}
For a monic polynomial $f(t)\in\ZZ[t]$ such that $f(0)\neq 0$ the following conditions are equivalent.
\begin{enumerate}[label={\textnormal{(\alph*)}},topsep=4bp,parsep=1px]
\item $\rho(f)=1$,
\item $\spec(f)\ \subseteq\  D^1:=\{\mu\in\CC: |\mu|\leq 1\}$,
\item $\spec(f)\ \subseteq\  \mathbb{S}^1:=\{\mu\in\CC: |\mu|= 1\}$,
\item all elements of $\spec(f)$ are roots of unity,
\item $f(t)$ is a product of irreducible cyclotomic polynomials.
\end{enumerate}
\end{theorem}
Slightly abusing the terminology we say that a monic polynomial  $f(t)\in\ZZ[t]$ with $f(0)\neq 0$ is \dff{cyclotomic} if $f(t)$ satisfies the equivalent conditions of Theorem \ref{thm:Kronecker}.
Following \cite{Pcyclotalgebras} we say that a Hom-finite triangulated category (resp.~a finite-dimensional $k$-algebra) is of \dff{cyclotomic type} if its Coxeter polynomial is defined and it is cyclotomic. We recall some   motivating examples.

\begin{example}\label{ex:cyccats}
\begin{enumerate}[label={\textnormal{(\alph*)}},topsep=4bp,parsep=0px]
\item By \cite{DlabRingelEigenvalues} (see also \cite{RCox, Pcyclotalgebras}), the path algebra $A=kQ$ of an acyclic quiver $Q$ is of cyclotomic type if and only if the underlying graph of $Q$ is a Dynkin or a Euclidean graph.

\item Let $A$ be the canonical algebra in the sense of Ringel \cite{Ri} with weights $p_1,\ldots,p_s\geq 2$. Then $A$ has finite global dimension and by \cite[Proposition 7.8]{Lkth} the Coxeter polynomial of $A$ depends only on weights and it has the shape
    \begin{equation}\label{eq:can}
\coxp_A(t)=(t-1)^2\prod_{i=1}^s \frac{t^{p_i}-1}{t-1}.
    \end{equation}
    In particular, $A$ is of cyclotomic type. Moreover, by Lemma \ref{lem:trianginv} so is the bounded derived category $\Db({\rm coh}\,\XX)$ of coherent sheaves over a weighted projective line $\XX=\XX(p_1,\ldots,p_s)$ in the sense of Geigle-Lenzing \cite{GL}, over an algebraically closed field.
\item Let $\XX$ be a smooth complete variety over an algebraically closed field $k$ of characteristic 0. If the dimension of $\XX$ is $n$ and the  Grothendieck group $K_0(\XX)=K_0(\Db({\rm coh}\,\XX))$ has finite rank $m$, then by \cite[Theorem 3.1]{ChenLu}, the Coxeter polynomial of the category $\CD=\Db({\rm coh}\,\XX)$ has the shape
    \begin{equation}\label{eq:smooth}
\coxp_\CD(t)=(t+(-1)^n)^m
    \end{equation}
     In particular, $\CD$ is of cyclotomic type.
\item All fractionally Calabi-Yau  categories are of cyclotomic type by \cite{Pcyclotalgebras}, cf.~\cite{LadkaniICRA}.
\item All gentle algebras are of cyclotomic type by \cite[Theorem C]{JM2}.
\item The authors in  \cite{MP, MP2} described how (certain) cyclotomic factors of $\coxp_A(t)$ are related with the existence of (certain) tubular families in the Auslander-Reiten quiver of $\Db(A)$,  for an arbitrary algebra $A$ of finite global dimension.
\end{enumerate}
\end{example}


Recall that the existence of a tilting sheaf over a smooth variety $\XX$ is a difficult problem studied by many authors, see \cite{HPKings, ChenLu} and references therein. As an application of numerical properties of the Coxeter polynomial consider the following fact.

\begin{lemma}\label{lem:tiltingsheaf}
Let $\XX$ be a smooth complete variety over an algebraically closed field $k$ of characteristic 0. Assume that $\XX$ has odd dimension $n$ and the Grothendieck group $K_0(\XX)=K_0(\Db({\rm coh}\,\XX))$ has (finite) odd rank $m$. Then there is no titling sheaf in ${\rm coh}\,\XX$.
\end{lemma}
\begin{proof} 
Assume that there exists a tilting sheaf $T\in {\rm coh}\,\XX$. Then the Grothendieck group $K_0(\XX)$ is free and the endomorphism algebra $A:={\rm End}_\XX(T)$ has finite global dimension, cf.~\cite{ChenLu}. Moreover,  there is an equivalence of bounded derived categories $\CD:=\Db({\rm coh}\,\XX)$ and $\CD':=\Db(\mod A)$. So by Lemma \ref{lem:trianginv} and \cite[Theorem 3.1]{ChenLu} (see \eqref{eq:smooth}), the Coxeter polynomials coincide and they have the shape $\coxp_{A}(t)=\coxp_\CD(t)=(t+(-1)^n)^m$. Observe that this polynomial is not palindromic in case $n$ and $m$ are odd, thus we get the contradiction with the known fact that the Coxeter polynomial of an algebra of finite global dimension is palindromic, see Remark \ref{rem:coxp}(d),(e). This shows that $\XX$ does not admit a tilting sheaf.
\end{proof}

Observe that by \eqref{eq:smooth} the Coxeter polynomial of a smooth complete variety with $n$ and $m$ odd as above is antipalindromic. Recall that a polynomial $\coxp(t)=a_nt^n+\ldots+a_1t+a_0\in\ZZ[t]$ is \dff{antipalindromic} if $a_i=-a_{n-i}$ for $0\leq i \leq n$, equivalently, if $\coxp(t)=-t^n\coxp(t^{-1})$. It is easy to see that the product of two palindromic or two antipalindromic polynomials is palindromic; and the product of a palindromic polynomial and an antipalindromic polynomial is antipalindromic.

To the best of our knowledge a first explicit example of an antipalidromic Coxeter polynomial of a (Gorenstein) algebra appeared in \cite[Example 6.20]{JM2}. Let us study it in more detail below.

\begin{example}\label{ex:gentlemala} Let $A=kQ/I$ be the path algebra of the following bound quiver:
 \begin{equation}\label{eq:gentlemala}
 \xymatrix{1 \ar@/^7pt/[r]^-{\alpha}="a" & {2} \ar@/^7pt/[l]^-{\beta}="b"
\ar@{.}@/^3pt/"a"!<7pt,-6pt>;"b"!<7pt,7pt>
\ar@{.}@/^7pt/"b"!<-3pt,6pt>;"a"!<-3pt,-4pt> }
\end{equation}
with $I=(\alpha\beta, \beta\alpha)$ (the dotted lines indicate the relations, cf.~\cite{ASS}). The algebra $A$ is selfinjective, thus it satisfies (D2) of Definition \ref{def:coxp}, cf.~Section \ref{sec:selfinj}. The Cartan matrix of $A$ has the shape $C_A={\scriptsize\left[\begin{array}{cc}\!1\!&\!1\!\\\!1\!&\!1\!\end{array}\right]}$ thus ${\rm det}(C_A)=0$ so (D1) does not hold. To compute the Coxeter polynomial we study directly the Auslander-Reiten translation. We easily see that $\tau(P_1)=\shifts^{-1}\nu(P_1)=\shifts^{-1}(\inj_1)=\shifts^{-1}(P_2)$ (here $P_i$ and $\inj_i$ denote the stalk complexes of an indecomposable projective, resp.~injective module associated to the vertex $i=1,2$). Similarly, $\tau(P_2)=\shifts^{-1}(P_1)$. This shows that the matrix of $[\tau]=-[\nu]$ in the basis of projectives has the shape $-{\scriptsize\left[\begin{array}{cc}\!0\!&\!1\!\\\!1\!&\!0\!\end{array}\right]}$, thus $\varphi(t)=t^2-1$.
\end{example}

Given a matrix $M\in\MM_n(R)$ for $R=\ZZ$ or $R=\QQ$, we set  $\spec(M):=\spec(\chp{M}(t))$ and $\rho(M):=\rho(\chp{M}(t))$. Similarly, for an endomorphism $F:K\to K$ of a finitely generated free  $R$-module $K$ we  define $\spec(F)$ and $\rho(F)$ with respect to any matrix of $F$.

\begin{proposition}\label{prop:specofPhi} Let $\CD$ be a Hom-finite triangulated category as in Definition \ref{def:coxp}. Let $\Phi=\Phi_\CD$ be the Coxeter transformation,  $\coxp(t)=\coxp_\CD(t)$ the Coxeter polynomial, and $\langle -,- \rangle_\CD$  the Euler characteristic of $\CD$.
 Then the following holds.
 \begin{enumerate}[label={\textnormal{(\alph*)}},topsep=4bp,parsep=1px]
 \item If  $\coxp(t)$ is palindromic or antipalindromic then  $\spec(\Phi)=\spec(\Phi^{-1})$, in particular, $\rho(\Phi)=\rho(\Phi^{-1})$.
\item If $\Phi$ and $\Phi^{-1}$ are conjugate then $\coxp(t)$ is palindromic or antipalindromic.
 \item If  $\langle -,- \rangle_\CD$ is non-degenerate then $\Phi$ and $\Phi^{-1}$ are conjugate and $\coxp(t)$ is palindromic.

 \end{enumerate}
\end{proposition}
\begin{proof} 
Since $\Phi:K\to K$ is a group automorphism, if we identify $\Phi$ with its matrix in $\MM_n(\ZZ)$ in a fixed basis of $K=K_0(\CD)$  then we have $\det(\Phi)=(-1)^s$ for some $s\in\{0,1\}$.
It is known that the characteristic polynomial of the inverse of an arbitrary invertible matrix $M\in\MM_n(\QQ)$ satisfies
\begin{equation}\label{eq:chpinv}\chp{M^{-1}}(t)\cdot {\rm det}(M)=(-t)^n\chp{M}(t^{-1}).\end{equation}
Thus if $\coxp(t)=\chp{\Phi}(t)$ is palindromic  or antipalindromic, that is, $\coxp(t)=(-1)^dt^n\coxp(t^{-1})$ for some $d\in\{0,1\}$, we have that:
$$
(-1)^s\chp{\Phi^{-1}}(t)=\chp{\Phi^{-1}}(t)\det(\Phi)=(-t)^n\coxp(t^{-1})
=(-1)^n(-1)^d\coxp(t),
$$
so $\chp{\Phi^{-1}}(t)=\pm \chp{\Phi}(t)$. This means that $\spec(\Phi)=\spec(\Phi^{-1})$, in particular, $\rho(\Phi)=\rho(\Phi^{-1})$, so (a) holds.

To show (b), assume that $\Phi$ and $\Phi^{-1}$ are conjugate. It means that $\chp{\Phi}(t)=\chp{\Phi^{-1}}(t)$ thus by  \eqref{eq:chpinv} we have
\begin{equation}\label{eq:chpconj}
(-1)^s\coxp(t)=(-1)^nt^n\coxp(t^{-1}),
\end{equation}
so $\coxp(t)=\pm t^n\coxp(t^{-1})$, which means that $\coxp(t)$ is palindromic or antipalindromic.

To show (c), assume that the Gram matrix $C=C_\CD$ of the Euler characteristic $\eulfs_\CD$ is invertible. Then $\Phi=-C^{-1}C^\tr$ as matrices in the same basis, see Remark \ref{rem:coxp}(c). In this case
$$C\Phi C^{-1}=-CC^{-1}C^\tr C^{-1}=-C^\tr C^{-1}=\Phi^{-\tr}\sim\Phi^{-1},$$
which means that $\Phi$ and $\Phi^{-1}$ are conjugate. So as in (b),  $\chp{\Phi}(t)=\chp{\Phi^{-1}}(t)$ and the identity \eqref{eq:chpconj}  holds with $s+n$ even
since in this case $\det(\Phi)=\det(-C^{-1}C^\tr)=(-1)^n$. Thus $\coxp(t)=t^n\coxp(t^{-1})$ so $\coxp(t)$ is palindromic.
\end{proof}

\begin{remark}\label{rem:Han}
(a) If $\CD=\per A$ for a finite-dimensional  algebra $A$ of finite global dimension, then the equality of spectral radii $\rho(\Phi_A)=\rho(\Phi_A^{-1})$ of the Coxeter transformation $\Phi_A=\Phi_{\per A}$ and its inverse was observed before for some particular cases, for instance for hereditary algebras in \cite{DlabRingelEigenvalues} 
 and for elementary $d$-representation-infinite algebras in \cite[Theorem D]{HanEntropy} (the latter with the use of non-trivial methods related with the categorical entropy of a Serre functor).  Proposition \ref{prop:specofPhi}(a) implies that $\rho(\Phi_A)=\rho(\Phi_A^{-1})$ holds  for a large class of Gorenstein algebras $A$ including all algebras of finite global dimension, cf.~Remark \ref{rem:coxp}(d),(e).

 (b) The question whether $\Phi_\CD$ and $\Phi_{\CD}^{-1}$ are always conjugate is interesting itself, and it seems to be an open problem. Note that a Serre functor commutes with any triangle auto-equivalence $\CF:\CD\to\CD$, that is, any such $\CF$ induces the identity $\Phi_{\CD}=F\Phi_{\CD}F^{-1}$, so in general not $\Phi_{\CD}^{-1}=F\Phi_{\CD}F^{-1}$, see \cite[Proposition 1.3]{BondalOrlov} and the proof of Lemma \ref{lem:trianginv}.
\end{remark}

Inspired by the above discussion we can formulate the following specialized variants of Problem \ref{prob:LP}, the issues around which the results of next sections are centered.

\begin{problems}\label{prob:moje} Let $A$ be an arbitrary Gorenstein algebra.
\begin{enumerate}[label={\textnormal{(\roman*)}},topsep=3bp,parsep=-1px]
\item Is the Coxeter polynomial $\varphi_A(t)$ of $A$ always palindromic or antipalindromic?
\item Provide criteria to decide when $\varphi_A(t)$ is antipalindromic.
\item Discover further classes of algebras of cyclotomic type and provide a classification of such algebras.
\end{enumerate}
\end{problems}

\section{Canonical decomposition of the Coxeter polynomial}\label{sec:decomp}


In order to better capture key properties in this section we use the abstract language of bilinear lattices in the sense of Lenzing \cite{Lkth}, slightly generalized as follows.

\begin{definition}
A \dff{bilinear lattice} is a triple $K=(K, \eulfs, \Phi)$, where
\begin{itemize}[topsep=4bp,parsep=-1px]
\item $K$ is a lattice (that is, a finitely generated free abelian group),
\item $\eulfs:K\times K\to\ZZ$ is a $\ZZ$-bilinear map,
\item $\Phi:K\to K$ is a group automorphism,
\end{itemize}
satisfying the \lq\lq{\it adjunction formula}'':
\begin{equation}\label{eq:conj}
\eulf{x}{y}=-\eulf{y}{\Phi x},\quad\text{ for all } x,y\in K.
\end{equation}
The characteristic polynomial $\coxp_K(t):=\chp{\Phi}(t)\in\ZZ[t]$ of $\Phi$ we call the \dff{Coxeter polynomial} of $K$.
\end{definition}
We usually consider $K$ as above together with a fixed basis, in relation to which we consider the Gram matrix $C=C_K\in\MM_n(\ZZ)$ of the form $\langle -,- \rangle$ and we identify $K$ with $\ZZ^n$, where $n\geq 1$ is the rank of $K$. Elements of $\ZZ^n$ are treated as column vectors. With these conventions $\eulf{x}{y}=x^\tr C y$ for each $x,y\in K=\ZZ^n$. 
\begin{remark}\label{rem:lattice}
\begin{enumerate}[label={\textnormal{(\alph*)}},topsep=4bp,parsep=-1px]
\item We do not assume that $\eulfs$ is non-degenerate as in \cite{Lkth}. In particular, $\Phi$ is not uniquely determined by $\eulfs$.
\item Given a Hom-finite triangulated $k$-category $\CD$ having a Serre functor $\nu:\CD\to\CD$ whose Grothendieck group $K_0(\CD)$ is a lattice, the triple $K=(K_0(\CD),\eulfs_\CD,\Phi_\CD)$ forms a bilinear lattice with $\coxp_K(t)=\coxp_\CD(t)$ (see Definition \ref{def:coxp} and the Serre duality \eqref{eq:Serre}).
\end{enumerate}
\end{remark}
Given a bilinear lattice $K=(K, \eulfs, \Phi)$, by $\eulfssym:K\times K\to\ZZ$ we denote the  symmetrization of the form $\eulfs$,
given by $\eulfsym{x}{y}:=\eulf{x}{y}+\eulf{y}{x}$, cf.~\cite{Lkth}. We distinguish the following three subgroups in $K$:
\begin{itemize}[topsep=4bp,parsep=-1px]
\item  $R=\rad\eulfs:=\{x\in K:\eulf{x}{-}=0\}$, called the radical of  $\eulf{-}{-}$,
\item  $R'=\rad\eulfssym:=\{x\in K:\eulfsym{x}{-}=0\}$, called the radical of $\eulfssym$,

\item $X:=\{x\in K:\, \Phi x=x\}$.
\end{itemize}
Their basic properties are summarized below.

\begin{lemma}\label{lem:rad}
Let  $K=(K, \eulfs, \Phi)$ be a bilinear lattice with $C$ the Gram matrix of $\eulfs$. Then

\medskip

\noindent
\begin{tabular}{ll}
$(a)$\ \  $R=\{y\in K:\eulf{-}{y}=0\}$, &
$(b)$\ \  $R'=\{y\in K:\eulfsym{-}{y}=0\}$,\smallskip\\
$(c)$\ \  $R=\ker C\cdot = \ker C^\tr\cdot$,&
$(d)$\ \  $R'=\ker (C+C^\tr)\cdot$,\smallskip\\
$(e)$\ \  $R\subseteq R'$,&
$(f)$\ \  $X\subseteq R'$,\smallskip\\
$(g)$\ \  $\Phi(R)=R$.& \\
\end{tabular}
\end{lemma} 
\begin{proof}
To show (a) take $x\in R$. Thus for every $z\in K$ by \eqref{eq:conj} we have
$0=\eulf{x}{z}=-\eulf{\Phi^{-1}z}{x}$. Since $\Phi^{-1}$ is a bijection and $z$ is arbitrary this shows that $\eulf{-}{x}=0$. The opposite inclusion holds dually. Point (b) clearly holds since $\eulfssym$ is symmetric.

To see (c) and (d) recall that under the identification $K\cong \ZZ^n$ we have $\eulf{x}{y}=x^\tr Cy$ and $\eulfsym{x}{y}=x^\tr (C+C^\tr)y$ for any $x,y\in K$. In particular, $x\in R$ if and only if $x^\tr C=0$ if and only if $Cx=0$ by (a) (note that $\ker C\cdot, \ker C^\tr\cdot\subseteq K$ are well-defined). 
Similarly for (d). Point (e) follows obviously from (c) and (d).

To show (f) take $x\in X$, that is, $\Phi x=x$. Thus by \eqref{eq:conj} and (d) we have the following sequence of implications:
$$C\Phi x=C x\ \ \Rightarrow\ \ -C^\tr x=C x\ \ \Rightarrow\ \ 0=(C+C^\tr) x\ \ \Rightarrow\ \ x\in R'.$$
Finally, to show (g) take $x\in R$. Thus $0=\eulf{x}{z}=-\eulf{z}{\Phi x}$ for every $z\in K$. This means that $\Phi x\in R$ by (a). Therefore $\Phi(R)=R$ since $\Phi$ is a bijection.
\end{proof}

Observe that if $\eulfs$ is non-degenerate (i.e., ${\rm det}\,C\neq 0$) then always $R=0$ and $R'=X$, see e.g.~\cite[Lemma 2.4]{Lkth}. The case when $\eulfs$ is degenerate is more subtle (see Examples \ref{ex:gentlebig} and \ref{ex:Nak}) and it seems to be less investigated in this context. This inspires us to consider the following construction.

\begin{lemma}\label{lem:num}
Let  $K=(K, \eulfs, \Phi)$ be a bilinear lattice. Then the triple
$\ov{K}=(\ov{K},\ov{\eulfs}, \ov{\Phi})$ is a (well-defined) bilinear lattice, where
$\ov{K}:=K/R$ and $\ov{\eulfs}:\ov{K}\times \ov{K}\to\ZZ$, $\ov{\Phi}:\ov{K}\to\ov{K}$ are given by
$\ov{\eulf{\ov{x}}{\ov{y}}}:=\eulf{x}{y}$ and $\ov{\Phi}(\ov{x})=\ov{\Phi(x)}$, for all $x,y\in K$, and $\ov{x}$ denotes the coset $\ov{x}:=x+R$. Moreover, the bilinear form $\ov{\eulfs}$ is non-degenerate.
\end{lemma}
\begin{proof} 
It follows from Lemma \ref{lem:rad}(c) 
that  $R$ is a pure subgroup of $K$. Thus the group $K/R$ is free. To see that $\ov{\eulfs}$ is well-defined take $x,x_1,y,y_1\in K$ such that $\ov{x}=\ov{x_1}$ and $\ov{y}=\ov{y_1}$. By applying Lemma \ref{lem:rad}(a) we have
$$\ov{\eulf{\ov{x}}{\ov{y}}}=\eulf{x}{y}=\eulf{x}{y}+\eulf{x_1-x}{y}=\eulf{x_1}{y}=
\eulf{x_1}{y}+\eulf{x_1}{y_1-y}=\eulf{x_1}{y_1}=\ov{\eulf{\ov{x_1}}{\ov{y_1}}}.$$
And it is clear by construction that $\ov{\eulfs}$ is bilinear and non-degenerate. Similarly we check that $\ov{\Phi}$ is a well-defined group automorphism by using Lemma \ref{lem:rad}(g), and that \eqref{eq:conj} holds for $\ov{\eulfs}$ and $\ov{\Phi}$.
\end{proof}

By the above discussion the following notions are well-defined. 
\begin{definition}\label{def:rncoxp}
Let  $K=(K, \eulfs, \Phi)$ be a bilinear lattice and $R=\rad\eulfs$.
\begin{itemize}[topsep=4bp,parsep=-1px]
\item The characteristic polynomial $\rcoxp_K(t) := \chp{\Phi_{|R}}(t)$ of the restriction $\Phi_{|R}:R\to R$ we call the {\bf singular} (or \dff{radical}) \dff{Coxeter polynomial} of $K$.
\item The characteristic polynomial $\ncoxp_K(t) := \coxp_{\ov{K}}(t)=\chp{\overline{\Phi}}(t)$ of the induced map $\overline{\Phi}:K/R\to K/R$ we call the {\bf numerical Coxeter polynomial} of $K$.
\end{itemize}
\end{definition}
Note that if $K=K_0(\CD)$ for a triangulated category as in Remark \ref{rem:lattice}(b) then the quotient group $\ov{K}=K/R$ is known as the \dff{numerical Grothendieck group}, see \cite{Bridgeland}. In this case we set $\rcoxp_\CD(t):=\rcoxp_{K}(t)$ (resp.~$\ncoxp_\CD(t):=\ncoxp_{K}(t)$) and call it the singular (resp.~numerical) Coxeter polynomial of $\CD$. Similarly for a Gorenstein algebra $A$ we set $\rcoxp_A(t):=\rcoxp_{\per A}(t)$ (resp.~$\ncoxp_A(t):=\ncoxp_{\per A}(t)$).

\smallskip

The following fact is a more general version of Theorem A from the introduction.
\begin{proposition}
\label{prop:coxpdecomp} Let  $K=(K, \eulfs, \Phi)$ be a bilinear lattice. Let $n\geq 1$ be the rank of $K$ and  $c=\rk R \geq 0$ the rank of the radical $R=\rad\eulfs$ of the form $\eulfs$.
Then the following hold.
\begin{enumerate}[label={\textnormal{(\alph*)}},topsep=4bp,parsep=1px]
\item The polynomial $\rcoxp_K(t)\in\ZZ[t]$ is a monic polynomial of degree $c$  and $\rcoxp_K(0)=\pm 1$.
\item The polynomial $\ncoxp_K(t)\in\ZZ[t]$ is a monic palindromic polynomial of degree $n-c$ and $\ncoxp_K(0)= 1$.
\item The Coxeter polynomial of $K$ decomposes as $\coxp_K(t) = \rcoxp_K(t) \cdot \ncoxp_K(t)$.
\end{enumerate}

\end{proposition}

\begin{proof} 
Since both polynomials $\rcoxp_K(t)$ and $\ncoxp_K(t)$ are characteristic polynomials of group automorphisms they are clearly integral monic polynomials and $\rcoxp_K(0)=\pm 1$,  $\ncoxp_K(0)= \pm 1$, see Lemmas \ref{lem:rad}(g) and \ref{lem:num}. The claims on degrees are obvious since $\deg\rcoxp_K(t)=\rk R=c$ and $\deg\ncoxp_K(t)=\rk K/R=n-c$ (note that $R$ is a direct summand of $K$).

To show (c) and the palindromicity of $\ncoxp_K(t)$ take a $\ZZ$-basis $b_1,\ldots,b_c$   of $R$ and a supplement $b_{c+1},\ldots,b_n$ to a $\ZZ$-basis of $K$, that is,  $K=R\oplus N$ where $N=\ZZ b_{c+1}\oplus\ldots\oplus\ZZ b_n$.  Thus by Lemma \ref{lem:rad}(a),(g), the Gram matrix $C$ of $\eulfs$ and the matrix of $\Phi$  with respect to the basis $b_1,\ldots,b_c,b_{c+1},\ldots,b_n$ of $K$ have the following block forms:
\begin{equation}\label{eq:Cb}
C=\left[\begin{array}{c|c}\eulf{R}{R}&\eulf{R}{-}\\\hline \eulf{-}{R}&C^N\end{array}\right]=\left[\begin{array}{c|c}0&0\\\hline 0&C^N\end{array}\right],
\quad
\Phi=\left[\begin{array}{c|c}\Phi^R&*\\\hline 0&\Phi^N\end{array}\right],
\end{equation}
 where $C^N\in\MM_{n-c}(\ZZ)$ is the Gram matrix of $\ov{\eulfs}$, $\Phi^N\in\MM_{n-c}(\ZZ)$ is the matrix of $\ov{\Phi}$ in the basis $\ov{b}_{c+1},\ldots,\ov{b}_n$ of $\ov{K}=K/R$, and $\Phi^R\in\MM_c(\ZZ)$, the matrix of $\Phi_{|R}$. 
 In particular,
  $$\coxp_K(t)=\chp{\Phi}(t)=\chp{\Phi^R}(t)\cdot\chp{\Phi^N}(t)=\rcoxp_K(t) \cdot \ncoxp_K(t).$$
Moreover, $C\Phi=-C^\tr$ by \eqref{eq:conj} thus we have
\begin{equation}\label{eq:Cbrachunekduzy}
-C^\tr=\left[\begin{array}{c|c}0&0\\\hline 0&-(C^N)^\tr\end{array}\right]=\left[\begin{array}{c|c}0&0\\\hline 0&C^N\end{array}\right]\cdot\left[\begin{array}{c|c}\Phi^R&*\\\hline 0&\Phi^N\end{array}\right]
=\left[\begin{array}{c|c}0&0\\\hline 0&C^N\Phi^N\end{array}\right].
\end{equation}
Therefore  $C^N\Phi^N=-(C^N)^\tr$ (alternatively, this follows from \eqref{eq:conj} for $\ov{K}$ by Lemma \ref{lem:num}). Since $\ov{\eulfs}$ is non-degenerate by Lemma \ref{lem:num} then $\det C^N\neq 0$ and so we have $\Phi^N=-(C^N)^{-1}(C^N)^\tr$. This implies that $\ncoxp_K(t)=\chp{\Phi^N}(t)$ is palindromic by Remark \ref{rem:coxp}(e).
In particular, $\ncoxp_K(0)=1$ since $\ncoxp_K(t)$ is monic.
\end{proof}

The following conclusion provides a partial answer to Problem \ref{prob:moje}(i).

\begin{corollary}\label{cor:apal} Given a bilinear lattice  $K=(K, \eulfs, \Phi)$,   then the Coxeter polynomial $\coxp_K(t)$ is palindromic or antipalindromic in each of the following two cases: 
\begin{enumerate}[label={\textnormal{(\alph*)}},topsep=4bp,parsep=1px]
\item $c=\rk R \leq 1$,
\item $\Phi_{|R}$ is periodic, that is, $\Phi_{|R}^s={\rm Id}_R$ for some $s\geq 1$.
\end{enumerate}
\end{corollary}
\begin{proof}
(a) If $c=0$ then $\coxp_K(t)=\ncoxp_K(t)$ is palindromic by Proposition \ref{prop:coxpdecomp}. If $c=1$ then $\coxp_K(t) = \rcoxp_K(t) \cdot \ncoxp_K(t)$ where $\ncoxp_K(t)$ is palindromic and $\rcoxp_K(t)$ is monic of degree 1 with $\rcoxp_K(0)=\pm 1$, thus $\rcoxp_K(t)=t\pm 1$. 

\smallskip
(b) 
 If $\Phi_{|R}$ is periodic then all eigenvalues of $\Phi_{|R}$ are roots of unity, so $\rcoxp_K(t)$ is cyclotomic by Theorem \ref{thm:Kronecker} (cf.~\cite[Theorem 2.10]{Pcyclotalgebras}). In particular, $\rcoxp_K(t)$ is a product of irreducible cyclotomic polynomials. It is known that $m$-th cyclotomic polynomial $\cyc_m$ is palindromic for all $m\geq 2$ and $\cyc_1=t-1$ is antipalindromic. Thus $\rcoxp_K(t)$ is palindromic or antipalindromic and, by Proposition \ref{prop:coxpdecomp}, so is $\coxp_K(t)$.
\end{proof}

\begin{corollary}\label{cor:trianginvrn} Let $\CD$ and $\CD'$ be  Hom-finite triangulated categories as in Definition \ref{def:coxp}.
 If $\CD$ and $\CD'$ are triangle equivalent  then $\rcoxp_\CD(t)=\rcoxp_{\CD'}(t)$ and $\ncoxp_\CD(t)=\ncoxp_{\CD'}(t)$.
\end{corollary}

\begin{proof} 
  Let $\CF:\CD\to\CD'$ be a triangle equivalence. Then the induced map $F=[\CF]:K_0(\CD)\to K_0(\CD')$ is an isometry, $\Phi_{\CD'}=F\Phi_{\CD}F^{-1}$, 
    and $\coxp_\CD(t)=\coxp_{\CD'}(t)$ by Remark \ref{rem:eulf}(a) and Lemma \ref{lem:trianginv}.
These properties imply  that $F(R)=R'$ where $R=\rad\eulfs_\CD$ and $R'=\rad\eulfs_{\CD'}$,  so  $\ov{F}:K_0(\CD)/R\to K_0(\CD')/R'$ given by $\ov{F}(\ov{x})=\ov{(F(x))}$ is a well-defined group isomorphism satisfying $\ov{\Phi}_{\CD'}=\ov{F}\,\ov{\Phi}_{\CD}\ov{F}^{-1}$. 
This implies that $\ncoxp_\CD(t)=\ncoxp_{\CD'}(t)$. Thus $\rcoxp_{\CD}(t)=\frac{\coxp_{\CD}(t)}{\ncoxp_{\CD}(t)}=\frac{\coxp_{\CD'}(t)}{\ncoxp_{\CD'}(t)}=\rcoxp_{\CD'}(t)$ by Proposition \ref{prop:coxpdecomp}.
\end{proof}

{\it Proof of Theorem A from Introduction.} Let $A$ be a finite-dimensional Gorenstein algebra.
All the assertions on the Coxeter polynomial $\coxp_A(t)$ of $A$ of Theorem A, with  $c=\rk \rad \eulfs_\CD$, follow from Proposition \ref{prop:coxpdecomp} applied for the bilinear lattice $(K_0(\CD),\eulfs_\CD,\Phi_\CD)$ for $\CD=\per A$, see Remark \ref{rem:lattice}(b) and Remark \ref{rem:eulf}(b). To show the assertions concerning the rank $c$, note that since the Cartan matrix $C_A$ of $A$ is the Gram matrix of $\eulfs_\CD$, we have $c=\rk \rad \eulfs_\CD=\crk C_A$ by Lemma \ref{lem:rad}(c). 
 
 Finally,
we have the following  sequence of triangulated categories and functors  
\begin{equation}\label{eq:functors}
\per A\hookrightarrow \Db(A)\to \CD_{sg}(A),
\end{equation}
where $\CD_{sg}(A)=\Db(A)/{\rm per}\,A$ is  the singularity category, see \cite{HappelGorenstein,Buch}. Extending Happel's observations from \cite[\S4]{HappelGorenstein} to arbitrary field, passing to the Grothendieck groups \eqref{eq:functors} yields the exact sequence of abelian groups
\begin{equation}\label{eq:groups}
 K_0(\per A)\overset{\comp_A}{\longrightarrow} K_0(\Db(A))\longrightarrow K_0(\CD_{sg}(A))\to 0,
\end{equation}
where  $\comp_A$ is the composition matrix, that is, the matrix of the Cartan homomorphism  in the bases of indecomposable projectives in $K_0(\per A)$ and simples in $K_0(\Db(A))$, respectively, see Remark \ref{rem:eulf}(b). Since $C_A=\F_A\cdot \comp_A$ with $\F_A={\rm diag}(\dim_k{\rm End}_{A}(S_i))_{i=1}^n\in\MM_n(\ZZ)$, it follows that $\ker C_A\cdot=\ker \comp_A\cdot$ as subgroups of $K_0(\per A)$, thus again by Lemma \ref{lem:rad}(c) we can extend \eqref{eq:groups} to the exact sequence
\begin{equation}\label{eq:longgroups}
0\to \rad\langle-,-\rangle_\CD \longrightarrow K_0(\per A)\overset{\comp_A}{\longrightarrow} K_0(\Db(A))\longrightarrow K_0(\CD_{sg}(A))\to 0.
\end{equation}
Thus applying the additivity of the rank function to \eqref{eq:longgroups} we get than ${\rm rk}\,\rad\langle-,-\rangle = {\rm rk}\, K_0(\CD_{sg}(A))$, since the ranks of $K_0(\per A)$ and $K_0(\Db(A))$ coincide (see Remark \ref{rem:eulf}(b)).
\hfill$\Box$

\medskip

Note that while $R=\rad\langle-,-\rangle$ is free (as a subgroup of a free group), $K_0(\CD_{sg}(A))$ is not necessarily free. For instance, for $A=k[t]/(t^2)$, the sequence \eqref{eq:longgroups} takes the form:
$$0\to 0 \to \ZZ\overset{[2]}{\to} \ZZ\to \ZZ/2\ZZ\to 0.$$

\section{Gentle algebras}\label{sec:gentle}

Let $k$ be a field and let $(Q,I)$ be a finite bound quiver, that is, $I\subseteq kQ$ is an admissible ideal of the path algebra $kQ$ of a quiver $Q=(Q_0,Q_1)$ with finite set of vertices $Q_0$ and finite set of arrows $Q_1$, see \cite{ASS} for the details. We say that the bound quiver $(Q,I)$ is \dff{gentle}  if it satisfies the following conditions (cf.~\cite{AS,JM2}):

\begin{itemize}[topsep=2px,parsep=-1px]
\item the ideal $I$ is generated by paths of length two,
 \item any vertex $i\in Q$ is the source of at most two arrows and  the target of at most two arrows,
 \item for any arrow $\beta\in Q_1$ there is at most one arrow $\alpha$ such that $\alpha\beta \notin I$, and at most one arrow $\gamma$ such that $\beta\gamma \notin I$,
 \item for any arrow $\beta\in Q_1$ there is at most one arrow $\alpha$ such that $0 \neq \alpha\beta \in I$, and at most one arrow $\gamma$ such that $0 \neq \beta\gamma \in I$.
\end{itemize}
 Here we always assume that $Q$ is connected,  has at least one arrow, and that $Q_0=\{1,\ldots,n\}$, for some $n\geq 1$. We say that a finite-dimensional $k$-algebra $A$ is \dff{gentle} if  $A\cong kQ/I$ for a gentle bound quiver $(Q,I)$.
Recall that by \cite{GeiRei05} any gentle algebra is Gorenstein and that the class of gentle algebras contains algebras of arbitrary global dimension, including infinite.

Following \cite{OPS18}, with a gentle bound quiver $(Q,I)$ we associate the \dff{marked ribbon graph} $\GPC(Q,I):=(G,\leq)$, that is, $G$ is an undirected graph (with possible multiple edges and loops) and $\leq$ is a partial order on the set of half-edges of $G$ such that, for any vertex $v$ of $G$, the restriction of $\leq$ to the set of all half-edges incident to $v$ is a linear order (we refer to \cite{OPS18} and \cite{JM2} for the detailed definitions). The marked ribbon graph $\GPC(Q,I)=(G,\leq)$ is constructed as follows:
\begin{itemize}[topsep=3px,parsep=-1px]
\item The set of vertices of $G$ is the set of the following paths in $Q$: we take all maximal paths in $(Q,I)$, that is, paths $\omega$ in $Q$ such that $\omega\notin I$ and for any arrow $\alpha$ in $Q$, $\alpha\omega,\omega\alpha\in I$; we also take all trivial paths $\varepsilon_i$ for all vertices $i\in Q_0$ such that either $i$ is the source or target of only one arrow, or $i$ is the target of exactly one arrow $\alpha$ and the source of exactly one arrow $\beta$, and $\alpha\beta \notin I$.
\item For every vertex of $G$ corresponding to a path $\omega$ in $Q$, there is a half-edge in $G$ incident
 to $\omega$ and labeled by $i$ for every vertex $i$ of $Q$ through which $\omega$ passes (including multiple passages).
\item The partial order $\leq$ is defined as follows: for each vertex $\omega$ of $G$, the vertices through which the path $\omega$ passes are ordered from starting vertex to ending vertex of $\omega$.
\end{itemize}
The properties of gentle bound quivers imply that in the above construction for every vertex $i$ of $Q$ there are precisely two half-edges labeled with $i$. We \lq\lq glue'' them together to obtain an edge labeled by $i$. In this way the set of edges of $G$ corresponds bijectively to the set of vertices $Q_0$ of $Q$.

Let $\omega=i_1i_2\ldots i_\ell$ be a walk in $G$ of length $\ell=\ell(\omega)\geq 1$, where $i_1, \ldots, i_\ell$ are (concatenable) edges in $G$. We assume that $\omega$ is reduced, that is, $i_t \neq {i}^{-1}_{t+1}$ for $t=1,\ldots,\ell-1$. For such $\omega$ and an integer $m\in\ZZ$, we described in \cite[Proposition 3.21]{JM2} an indecomposable perfect complex $X^\bullet_{m,\omega}\in\per A$ by means of respective \lq\lq unfolded diagram'' consisting of indecomposable projective $A$-modules $P_{i_1}, \ldots, P_{i_\ell}$ with $P_{i_1}$  positioned at cohomological degree $m$, see also \cite{ALP} and \cite{BekMer,Bob} (here for each $i\in Q_0$ we denote by $P_i:=\varepsilon_i A$ the indecomposable projective $A$-module associated with $i$).  Under the identification of $K_0(\per A)$ with $\oplus_{i=1}^n\ZZ[P_i]\cong\ZZ^n$ (cf.~Remark \ref{rem:eulf}(b)), the class $[X^\bullet_{m,\omega}]$ corresponds to the vector $(-1)^m\inc(\omega)$, where
\begin{equation}\label{eq:inc}
\inc(\omega):=\sum_{s=1}^{\ell}(-1)^{s-1}\bas_{i_{s}}\in\ZZ^n,
\end{equation}
and $\bas_i\in\ZZ^n$ denotes the $i$th vector of the standard basis of $\ZZ^n$, see \cite[Lemma 5.9]{JM2}.

The following technical fact, concerning the subgroups  of $K_0(\per A$) defined in Section \ref{sec:decomp}, is the main ingredient of the proof of Theorem B from Introduction.

\begin{proposition}\label{prop:gentleX}  Let $A=kQ/I$ be a gentle algebra and $\Phi_A=\Phi_{\CD}:K\to K$ its Coxeter transformation,  $\eulfssym_A:K\times K\to\ZZ$ the  symmetrization of the  Euler characteristic $\langle -,- \rangle_A=\langle -,- \rangle_\CD: K\times K\to\ZZ$, and  $q_A=q_\CD:K\to \ZZ$  the Euler quadratic form, where $\CD=\per A$ and $K=K_0(\CD)$. Then the following three subgroups of the Grothendieck group $K$ coincide:
\begin{enumerate}[label={\textnormal{(\alph*)}},topsep=4bp,parsep=1px]
\item $R'=\rad\eulfssym_A=\{x\in K:\eulfsym{x}{-}_A=0\}$,
\item $\ker q_A=\{x\in K:\ q_A(x)=0\}$,
\item $X=\{x\in K:\, \Phi_A\, x=x\}$.
\end{enumerate}
\end{proposition}

\begin{proof} 
First observe that $R' \subseteq \ker q_A$ since $q_A(x)=\eulf{x}{x}_A=\frac{1}{2}\eulfsym{x}{x}_A$. Whereas the opposite inclusion $\ker q_A \subseteq R'$ holds by the classical argument involving partial derivatives of $q_A$ used in \cite[1.1(1)]{Ri} since the Euler form $q_A$ of gentle algebra is non-negative by \cite[Theorem A]{JM2}.

 Recall that $X\subseteq R'$ by Lemma \ref{lem:rad}(f),  so it remains to show that $R'\subseteq X$.
 Take $0\neq x\in R'=\ker q_A$. By  \cite[Theorem 5.1(a)]{JM2}, $x=[X^\bullet_{m,\omega}]\in K_0(\per\,A)$ for some  $m\in \ZZ$ and a reduced closed walk $\omega$ of even length in the underlying graph $G$ of the marked ribbon graph $(G,\leq)=\GPC(Q,I)$ associated with $(Q,I)$. Then by \cite[Proposition 6.4]{JM2} we have
\begin{equation}\label{eq:Phim}\Phi_A^{-1}x = [X^\bullet_{m+m',{}_+\omega_+}],\end{equation}
where $m'=\ell(v)-2$ and ${}_+\omega_+=v^{-1}\cdot \omega\cdot v$ for some walk $v$ (the so-called anti-walk ending in $s(\omega)=t(\omega)$) and $\cdot$ denotes the reduced concatenation of walks. By \eqref{eq:inc} and the obvious properties of $\inc$ (see \cite[Lemma 5.5]{JM2}), the class \eqref{eq:Phim} in the basis of indecomposable projectives has the form:
$$
\begin{array}{lll}
(-1)^{m+m'}\inc(v^{-1}\cdot \omega\cdot v)&=&(-1)^{m+\ell(v)}\inc(v^{-1}\omega v)\ \ =\smallskip\\
&=&(-1)^{m+\ell(v)}(-(-1)^{\ell(v)}\inc(v) + (-1)^{\ell(v)}\inc(\omega) + (-1)^{\ell(v)+\ell(w)}\inc(v)))\smallskip\\
&=&(-1)^{m+\ell(v)}(-1)^{\ell(v)}\inc(\omega)\ =\ (-1)^{m}\inc(\omega),
\end{array}
$$
since $\ell(w)$ is even. Note that $(-1)^{m}\inc(\omega)$ corresponds to $[X^\bullet_{m,\omega}]$, cf.~\eqref{eq:inc}. Thus $\Phi_A^{-1} x=x$, equivalently, $\Phi_A x=x$.
\end{proof}

We refer to Example \ref{ex:Nak} to see algebras whose  subgroups $X$ and $R'$ do not coincide.

\medskip

{\it Proof of Theorem B from Introduction.} Let $A$ be a gentle algebra. We use the notation from the statement of Proposition \ref{prop:gentleX}. Take $x\in R=\rad\eulfs_A$. Then $x\in R'=\rad\eulfssym_A$ by Lemma \ref{lem:rad}(e), thus $\Phi x=x$ by Proposition \ref{prop:gentleX}, where $\Phi=\Phi_A$. This means that $\Phi_{|R}={\rm Id}_R$, therefore the singular Coxeter polynomial has the shape $\rcoxp_A(t) = \chp{\Phi_{|R}}(t)=(t-1)^c$, where $c=\crk C_A=\rk R$, see Definition \ref{def:rncoxp} and Lemma \ref{lem:rad}(c). So applying Theorem A (cf.~Proposition \ref{prop:coxpdecomp}) we get that $\coxp_A(t) = (t-1)^c \cdot \ncoxp_A(t)$, where $\ncoxp_A(t)$ is palindromic. This means that the Coxeter polynomial $\coxp_A(t)$ is palindromic or antipalindromic. Moreover, $(t-1)^c$ is palindromic if and only if $c$ is even so  this is precisely the case when $\coxp_A(t)$ is palindromic. \hfill$\Box$

\medskip
We finish this section with a more detailed analysis of an exemplary gentle algebra of infinite global dimension.
\begin{example}\label{ex:gentlebig}
Let $A=kQ/I$ be the gentle algebra with the following gentle bound quiver $(Q,I)$:
$$\xymatrix{{1} \ar@/^7pt/[r]^-{}="a" &
{2}\ar@/^7pt/[l]^-{}="b"\ar[r]="c"&
{3}\ar@/^7pt/[r]^-{}="d"\ar@/_7pt/[r]^-{}="e"&
{4}\ar[r]="f"&5\ar@/^7pt/[r]^-{}="g"&{6}\ar@/^7pt/[l]^-{}="h"
\ar@{.}@/^7pt/"a"!<0pt,0pt>;"b"!<0pt,0pt>
\ar@{.}@/^7pt/"b"!<0pt,0pt>;"a"!<0pt,0pt>
\ar@{.}@/^7pt/"c"!<-15pt,0pt>;"d"!<0pt,0pt>
\ar@{.}@/^7pt/"d"!<0pt,0pt>;"f"!<-20pt,0pt>
\ar@{.}@/^7pt/"g"!<0pt,0pt>;"h"!<0pt,0pt>
\ar@{.}@/^7pt/"h"!<0pt,0pt>;"g"!<0pt,0pt> }$$
Then under the identification $K_0(\per A)=\oplus_{i=1}^6\ZZ[P_i]\cong\ZZ^6$ we have:
$$C_A=\left[{\scriptsize \begin {array}{cccccc} 1&1&0&0&0&0\\ 1&1&0&0
&0&0\\ 1&1&1&0&0&0\\ 1&1&2&1&0&0
\\ 1&1&1&1&1&1\\ 1&1&1&1&1&1
\end {array}} \right],\quad \Phi_A=\left[ {\scriptsize\begin {array}{rrrrrr} 0&-1&-1&-1&-1&-1\\ -1
&0&0&0&0&0\\ 1&1&0&-1&0&0\\ -1&-1&
1&2&0&0\\ 1&1&0&0&1&0\\ 0&0&0&0&-1
&0\end {array}} \right],
$$
where the matrix $\Phi_A$ is computed by applying the Serre functor 
induced by the Nakayama functor $\nu=D{\rm Hom}_A(-,A)$ as in Remark \ref{rem:NakioldD1}(a). In practice it relies on computing  projective resolutions of $\nu(P_j)=\inj_j$ for $j=1,\ldots,6$, to obtain presentations of $[\tau(P_j)]=[\shifts^{-1}\nu(P_j)]$ in the basis $\{[P_i]\}_{i=1}^6$. We verify directly that:

\smallskip

 \begin{tabular}{c}
 ${\rm crk}\,C_A=2,\ \ \ R=\ZZ[-1,1,0,0,0,0]^\tr\oplus \ZZ[0,0,0,0,-1,1]^\tr,\ \ \  R'=R\oplus \ZZ[0,0,-1,1,0,0]^\tr=X,$\medskip\\
$\coxp_A(t)=t^6 - 3t^5 + 3t^4 - 2t^3 + 3t^2 - 3t + 1=(t-1)^4(t^2+t+1)$,\medskip\\
$\rcoxp_A(t)=(t-1)^2$,\ \ $\ncoxp_A(t)=(t-1)^2(t^2+t+1)$. \\
\end{tabular}

\medskip
\noindent
It is interesting to notice that here $R\subsetneq R'=X$ thus $\ncoxp_A(t)$ has to have a factor $t-1$. But, since $\ncoxp_A(t)$ is always palindromic (see Theorem A), this factor is being \lq\lq corrected'' in $\ncoxp_A(t)$ to the palindromic form $(t-1)^2$.
\end{example}
In the next section we show several examples of Gorenstein algebras with $\rcoxp_A(t)$ different than $(t-1)^c$.

\section{Selfinjective algebras}\label{sec:selfinj}

Recall that a finite-dimensional $k$-algebra is selfinjective if the right $A$-module $A_A$ is injective (equivalently, if ${}_AA$ is injective). Clearly, a selfinjective algebra $A$ is Gorenstein, thus the Coxeter polynomial $\coxp_A(t)$ is defined. Recall that if $A$ is not semisimple then its global dimension is infinite.

\begin{proposition}\label{prop:selfinj}
Let $A$ be a selfinjective algebra. Then the Coxeter polynomial $\coxp_A(t)$ is cyclotomic, in particular, $\coxp_A(t)$ is palindromic or antipalindromic.
\end{proposition} 
\begin{proof} 
Let $\{P_i\}_{i=1}^n$ (resp.~$\{\inj_i\}_{i=1}^n$) be the complete set of representatives of isomorphism classes of indecomposable projective (resp.~injective) $A$-modules enumerated such that ${\rm top}\,P_i\cong{\rm soc}\, \inj_i$, $i=1,\ldots,n$. Since $A$ is selfinjective there is a permutation $\sigma:\{1,\ldots,n\}\to \{1,\ldots,n\}$ such that $\inj_i=P_{\sigma(i)}$. To determine $\coxp_A(t)$ we compute $\Phi_A=\Phi_{\per A}=-[\nu]$ directly (cf.~(D2) in Definition \ref{def:coxp}) where $\nu:\per A\to\per A$ is the Serre functor induced by the Nakayama functor $\nu=D{\rm Hom}_A(-,A)$ as in Remark \ref{rem:NakioldD1}(a).

Since $\nu(P_i)=\inj_i=P_{\sigma(i)}$ for each $i=1,\ldots,n$, it follows that the matrix of $\Phi=\Phi_A$ in the basis $\{[P_i]\}_{i=1}^n$ of $K_0(\per A)$ (cf.~Remark \ref{rem:eulf}(b)) equals $-P(\sigma)$, where $P(\sigma)\in\MM_n(\ZZ)$ is the permutation matrix of $\sigma$. In particular, it means that $\Phi$ is periodic. So by applying Theorem \ref{thm:Kronecker} and the arguments of the proof of Corollary \ref{cor:apal}(b), we infer that $\coxp_A(t)=\chp{\Phi}(t)$ is cyclotomic thus it is palindromic or antipalindromic.
\end{proof}

Observe that since $\Phi=-P(\sigma)$ in the proof above, it means that $\Phi=\Phi_A$ for a selfinjective algebra $A$ is an orthogonal matrix. In particular, $\Phi$ is conjugate to $\Phi^\tr=\Phi^{-1}$, compare with Proposition \ref{prop:specofPhi}(b). 

The following special case of Proposition \ref{prop:selfinj} is inspired by \cite[Example 2.5]{LadkaniICRA}. Recall that a finite-dimensional algebra $A$ is called   weakly symmetric  if ${\rm top}\,P\cong{\rm soc}\,P$ for any indecomposable projective $A$-module $P$ (in particular, $A$ is selfinjective, see \cite[IV.6]{SkowYama}). We use the notation of Section \ref{sec:decomp}.

\begin{lemma}\label{lem:sym} Let $A$ be a weakly symmetric algebra. Then $X=0$, $R=R'$, $\coxp_A(t)=(t+1)^n$,  $\rcoxp_A(t) = (t+1)^c$ and $\ncoxp_A(t) = (t+1)^{n-c}$, where $c=\crk C_A$ is the corank of the Cartan matrix $C_A\in\MM_n(\ZZ)$ of $A$. In particular, $\coxp_A(t)$ is always palindromic.
\end{lemma}
\begin{proof}
Since $A$ is weakly symmetric then $\nu(P_i)=\inj_i=P_{i}$ for each $i=1,\ldots,n$, therefore $\Phi_A=-{\rm Id}$ and $C_A$ is a symmetric matrix, cf.~the proof of Proposition \ref{prop:selfinj}. Thus $X=0$, $R=\rad\eulfs=\rad\eulfssym=R'$, and $\coxp_A(t)=(t+1)^n$. The remaining assertions follow from Theorem A.
\end{proof}

As another illustration of Proposition \ref{prop:selfinj} we consider the following class of selfinjective Nakayama algebras. Given $n\geq 2$, let $Q^{(n)}$ be the cyclic quiver
 \begin{equation}\label{eq:Nak}
 \xymatrix@C=1pc@R=1pc{
  & {2} \ar@/^7pt/[rr] & & {3} \ar@/^7pt/[rd] &\\
 1 \ar@/^7pt/[ru] & & & & \vdots\\
  & n \ar@/^7pt/[lu]& &n\!-\!1 \ar@/^7pt/[ll] & \\
 }
\end{equation}
and let $A^{(n)}=kQ^{(n)}/J^n$,  where $J\subseteq kQ^{(n)}$ denotes the arrow ideal. Note that $A^{(2)}$ is the gentle algebra of Example \ref{ex:gentlemala}.

\begin{lemma}\label{lem:Nak} Let $A=A^{(n)}$ for some $n\geq 2$. Then
\begin{equation}\label{eq:coxpNak}
\coxp_A(t)=t^n-(-1)^n,\quad \  \rcoxp_A(t) = t^{n-1}-t^{n-2}+t^{n-3}-\ldots+(-1)^{n-2}t+(-1)^{n-1},\quad \  \ncoxp_A(t) = t+1.
\end{equation}
In particular, $\coxp_A(t)$ is antipalindromic if and only if $n$ is even.
\end{lemma} 
\begin{proof} We easily see that $\dim_k\Hom_{A}(P_i,P_j)=1$ for each $i,j\in\{1,\ldots,n\}$, so the Cartan matrix $C_A\in\MM_n(\ZZ)$ has all entries equal to 1. In particular, $\rk C_A=1$ and $\crk C_A=n-1$. Thus by Theorem A $\ncoxp_A(t)=t+1$.
 On the other hand, we check directly that $\nu(P_i)=I_i=P_{i+1}$ for all $i=1,\ldots,n-1$, and $\nu(P_n)=I_n=P_{1}$ (cf.~the proof of Proposition \ref{prop:selfinj}). This means that the matrix of $\Phi=\Phi_A$ in the basis $\{[P_i]\}_{i=1}^n$ of $K_0(\per A)$ equals $-P(\sigma)$, where $P(\sigma)\in\MM_n(\ZZ)$ is the permutation matrix of the full cycle $\sigma=(1,2,\ldots,n-1,n)$ whose characteristic polynomial is known to be $t^n-(-1)^n=\coxp_A(t)$. Therefore $\rcoxp_A(t)=\frac{\coxp_A(t)}{\ncoxp_A(t)}=\sum_{i=0}^{n-1}(-1)^it^{n-1-i}$ as in \eqref{eq:coxpNak}, see Theorem A.
\end{proof}

Finally, we compute more details for two cases of selfinjective Nakayama algebras $A^{(n)}$ to illustrate some of the notions and facts  of Section \ref{sec:decomp}. We work in $K_0(\per A)$ identified with $\oplus_{i=1}^n\ZZ[P_i]\cong\ZZ^n$.

\begin{example}\label{ex:Nak}

\def\ods{\smallskip}
\begin{center}
\begin{tabular}{cc}

For $A=A^{(3)}$:&For $A=A^{(4)}$:\ods\\
$C=\left[{\scriptsize\begin{array}{ccc}1&1&1\\1&1&1\\1&1&1\end{array}}\right]$, $\Phi=-\left[{\scriptsize\begin{array}{ccc}0&0&1\\1&0&0\\0&1&0\end{array}}\right]$
&
$C=\left[{\scriptsize\begin{array}{cccc}1&1&1&1\\1&1&1&1\\1&1&1&1\\1&1&1&1\end{array}}\right]$, $\Phi=-\left[{\scriptsize\begin{array}{cccc}0&0&0&1\\1&0&0&0\\0&1&0&0\\0&0&1&0\end{array}}\right]$
 \ods\\
 \begin{tabular}{c} ${\rm crk}\,C=2$,\ \ $X=0$,\ods\\
 $R=R'=\ZZ[-1,1,0]^\tr\oplus\ZZ[-1,0,1]^\tr$,\ods\\
 $\Phi_{|R}^6={\rm Id}_R$,\ods\\
  $\coxp(t)=t^3+1=(t^2-t+1)(t+1)$,\ods\\
 $\rcoxp(t)=t^2-t+1=\cyc_6$,\ods\\
 $\ncoxp(t)=t+1=\cyc_2$.
 \end{tabular}
&
\begin{tabular}{c}
 ${\rm crk}\,C=3$,\ \  $X=\ZZ[-1,1,-1,1]^\tr$,\ods\\
 $R=R'=\ZZ[-1,1,0,0]^\tr\oplus\ZZ[-1,0,1,0]^\tr\oplus\ZZ[-1,0,0,1]^\tr$,\ods\\
 $\Phi_{|R}^4={\rm Id}_R$,\ods\\
 \ $\coxp(t)=t^4-1=(t^3-t^2+t-1)(t+1)$,\smallskip\\
 $\rcoxp(t)=t^3-t^2+t-1=(t-1)(t^2+1)=\cyc_1\cyc_4$,\ods\\
  $\ncoxp(t)=t+1=\cyc_2$.
\end{tabular}

\end{tabular}
\end{center}
\end{example}

\let\OLDthebibliography\thebibliography
\renewcommand\thebibliography[1]{
  \OLDthebibliography{#1}
  \setlength{\parskip}{0pt}
  \setlength{\itemsep}{0pt plus 0.3ex}
}
\bibliographystyle{abbrv}
\bibliography{biblio}

\end{document}

%% file: makra.tex
\def\QQ{\mathbb Q}
\def\CC{\mathbb C}
\def\MM{\mathbb M}

\def\ZZ{\mathbb Z}
\def\XX{\mathbb{X}}

\def\CD{\mathcal{D}}

\def\CF{\mathcal{F}}

\def\Db{{\mathcal D}^b}
\def\Kb{\mathcal{K}^b}

\def\comp{\check{C}}
\def\F{F}

\newcommand{\inc}{\underline{\mathrm{inc}}}
\def\ov#1{\overline{#1}}
\def\chp#1{{\rm charp}_{#1}}
\newcommand{\tr}{{\rm{tr}}}

\def\spec{{\rm spec}}
\def\cyc{\phi}
\def\bas{e}
\def\proj{{\rm proj}\,}
\def\injs{{\rm inj}\,}
\def\rad{{\rm rad}\,}
\def\rk{{\rm rk}\,}
\def\crk{{\rm crk}\,}
\def\eulfs{\langle-,-\rangle}
\def\eulf#1#2{\langle #1,#2\rangle}
\def\eulfssym{(-,-)}
\def\eulfsym#1#2{(#1,#2)}

\def\shifts{\Sigma}
\def\per{{\rm per}\,}
\def\mod{{\rm mod}\,}
\newcommand{\gldim}{{\rm gl.dim}}
\def\inj{I}
\newcommand{\GPC}{\triangle}

\def\rcoxp{\varphi^R}
\def\ncoxp{\varphi^N}
\def\coxp{\varphi}

\def\dff#1{{\bf #1}}

\newcommand{\Hom}{\mathrm{Hom}}